\documentclass[11pt,reqno,a4paper]{amsart}
\usepackage[T1]{fontenc}
\usepackage{lmodern}
\usepackage{mathtools,amssymb,tikz-cd}
\usepackage[margin=1.05in]{geometry}
\usepackage{microtype}
\usepackage{enumitem}
\usepackage{graphicx,tikz,wrapfig}
\usetikzlibrary{arrows.meta}
\usetikzlibrary{calc, decorations.markings}
\usepackage{needspace}
\usepackage[colorlinks=true,linkcolor=blue,citecolor=blue,urlcolor=blue]{hyperref}
\IfFileExists{soul.sty}{\usepackage{soul}\setstcolor{red}}{}

\numberwithin{equation}{section}
\newtheorem{theorem}{Theorem}[section]
\newtheorem{proposition}[theorem]{Proposition}
\newtheorem{conjecture}[theorem]{Conjecture}

\newtheorem{lemma}[theorem]{Lemma}
\newtheorem{corollary}[theorem]{Corollary}
\theoremstyle{definition}
\newtheorem{definition}[theorem]{Definition}

\theoremstyle{remark}
\newtheorem{remark}[theorem]{Remark}

\DeclareMathOperator{\Spec}{Spec}

\DeclareMathOperator{\ord}{ord}
\DeclareMathOperator{\Ex}{Ex}
\DeclareMathOperator{\Sing}{Sing}
\DeclareMathOperator{\divisor}{div}
\DeclareMathOperator{\Supp}{Supp}

\DeclareMathOperator{\NC}{NC}
\DeclareMathOperator{\ind}{ind}

\newcommand{\OO}{\mathcal O}

\newcommand{\Q}{\mathbb Q}
\newcommand{\Z}{\mathbb Z}

\setlist[enumerate,1]{label=\textup{(\roman*)},leftmargin=*,itemsep=3pt}
\title[Bounds on the index of log Calabi--Yau surfaces]{Bounds on the index of log Calabi--Yau surfaces}
\author{Fabio Bernasconi, Jakub Witaszek and Zheng Xu}
\date{}
\hypersetup{pdftitle={Bounds on the index of log Calabi--Yau surfaces},
  pdfauthor={Fabio Bernasconi, Jakub Witaszek and Zheng Xu}}

\address{Dipartimento di Matematica ``Guido Castelnuovo'', SAPIENZA Università di Roma,
Piazzale Aldo Moro 5, I-00185, Roma}
\email{fabio.bernasconi@uniroma1.it}

\address{Northwestern University, Department of Mathematics, Lunt Hall, 2033 Sheridan Road, Evanston, IL 60208, USA}
\email{jakub.witaszek@northwestern.edu}

\address{Department of Mathematics, Southern University of Science and Technology (SUSTech), 1088 Xueyuan Rd, Nanshan District, Shenzhen, Guangdong, China, 518055}
\email{xuz6@sustech.edu.cn}

\begin{document}
\begin{abstract}
Let $(X,\Delta)$ be a semi-log canonical Calabi--Yau surface pair with standard coefficients over a perfect field $k$ of characteristic $p>42$.
We prove that $p$ does not divide the global index of $K_X+\Delta$. In the klt case, we further show that the global index is at most \(66\).
\end{abstract}
\maketitle
\setcounter{tocdepth}{1}
\tableofcontents

\section{Introduction}

Let $k$ be a field and let $X$ be a non-singular (or, more generally, log canonical) projective variety over $k$ with $K_X\equiv 0$.
In this case, the non-vanishing conjecture predicts that $K_X\sim_{\Q}0$. This is known in characteristic zero \cite{Gon13}, for surfaces over arbitrary fields \cite{Mum69,Tan16,Pos23} and for threefolds over perfect fields of characteristic $p>3$ \cite{XZ19,Xu24}.
When $K_X\sim_{\Q}0$, the least positive integer $m$ such that $mK_X\sim0$ is called the \emph{global index} of $X$.

Global indices of Calabi--Yau varieties are expected to satisfy strong finiteness properties.
For a smooth projective surface $S$ with numerically trivial canonical class, the results of Bagnera--de Franchis and Bombieri--Mumford \cite{BM77} show that $12K_S\sim 0$.
By a result of Beauville \cite{Bea83}, the index of a smooth complex projective threefold with numerically trivial canonical class is at most $66$ (see also \cite[Theorem 1.5]{Mas25} and \cite[\S 3]{ETW26}).
As is often the case with finiteness problems in the Minimal Model Program (MMP for short), it is natural to consider singular varieties and pairs in order to argue by induction on the dimension.
Recall that a $\Q$-divisor $\Delta=\sum_i a_i D_i$ has \emph{standard coefficients} if
\[
 a_i\in I_{\mathrm{std}}\coloneqq\left\{1-\frac{1}{n}\ \middle|\ n\in\Z_{>0}\right\}\cup\{1\}
 \quad\text{for every }i.
\]

\begin{conjecture}[Shokurov index conjecture, see \cite{Xu19,ETW26}]
Given an integer $d>0$, there exists a positive integer $n=n(d)$ such that $n(K_X+\Delta)\sim 0$ for every projective semi-log canonical pair $(X,\Delta)$ of dimension $d$ over a field $k$ with standard coefficients and $K_X+\Delta\equiv 0$.
\end{conjecture}

Our formulation is stronger than the usual one, as we require $n$ to be independent of the ground field and, in particular, of its characteristic.
In characteristic zero, Hacon, McKernan and Xu proved that the coefficients of $\Delta$ belong to a finite set depending only on $d$ \cite[Theorem 1.5]{HMX14}. Birkar proved the index conjecture when $(X,\Delta)$ is klt and $X$ is rationally connected \cite[Corollary 1.8]{Bir23}.
For log canonical surfaces $X$ with $K_X\equiv 0$ in characteristic zero, Blache proved that the global index is at most $21$ \cite{Bla95} (see also \cite{Mas25}).

In the course of our work on the abundance conjecture for log canonical threefolds \cite{BWX26a}, we needed to show that the global index of an slc Calabi--Yau surface pair is coprime to the characteristic, provided the latter is sufficiently large. We prove the following result, which is new even for normal log canonical Calabi--Yau surfaces.

\begin{theorem} \label{thm: main}
Let $k$ be a perfect field of characteristic $p>42$.
Let $(X, \Delta)$ be a projective semi-log canonical Calabi--Yau surface pair over $k$ with standard coefficients.
Then $p$ does not divide the global index of $K_X+\Delta$.
\end{theorem}
The bound $42$ in Theorem~\ref{thm: main} comes from the explicit global ACC for log Calabi--Yau surfaces proved in \cite[Theorem 5.4]{KTT+24}. For klt Calabi--Yau surfaces without boundary, we can improve this bound to $37$ (see Proposition~\ref{prop:kltCYnoboundary}).

For klt log Calabi--Yau surfaces, we obtain an explicit bound for Shokurov's index conjecture and a uniform bound on the Cartier indices of Weil divisors. For a positive integer $a$, we denote by $\Lambda(a)$ the least common multiple of the integers from $1$ to $a$.

\begin{corollary} \label{cor:klt_case}
	Let $k$ be a perfect field of characteristic $p>42$.
	Let $(X, \Delta)$ be a projective klt Calabi--Yau surface pair over $k$ with standard coefficients.
    Then
    \begin{enumerate}
        \item $p$ does not divide $\ind(K_X+\Delta)$ and $\ind(K_X+\Delta) \leq 66$,
        \item for every Weil divisor $D$ on $X$, the divisor $\ind(K_X+\Delta) \Lambda(22) D$ is Cartier.
    \end{enumerate}
    In particular, $p$ does not divide the Cartier index of any Weil divisor on $X$.
\end{corollary}

We leave the following questions open.
    \begin{enumerate}
        \item[(1)]
        Is there a bound (effective or not) on the global index of $K_X+\Delta$ in the slc case?
        \item [(2)] What is an explicit bound on the global index of klt Calabi--Yau surfaces with standard coefficients in characteristic $p<42$?
    \end{enumerate}

\subsection*{Acknowledgements.}
Fabio Bernasconi is partially supported by the 2025 Sapienza research grant \emph{Moduli spaces in positive and mixed characteristic}. Jakub Witaszek is
supported by NSF CAREER grant 2540921 and NSF grant 2401360. Zheng Xu is supported by start-up and matching funds (Y01286160) from the Southern University of Science and Technology (SUSTech).

\subsection*{AI disclosure.}
We devised the proof strategy and carried out the computations ourselves. We used ChatGPT to assist with the literature search, to assist with the exposition, and to review a final draft of the manuscript for grammatical and mathematical errors. We take full responsibility for the content of this article.

\section{Preliminaries}

We fix the notation and collect some results on klt surface singularities, log liftability and finite covers that we use in the proofs of the main results.

\subsection{Notation and terminology}

\begin{enumerate}
    \item Throughout the article, $k$ denotes an algebraically closed field of characteristic $p>0$, unless stated otherwise.
    We denote by $W(k)$ the ring of Witt vectors of $k$ and by $K$ the fraction field of $W(k)$.
    \item A variety is a connected, reduced, separated scheme of finite type over $k$. A curve (resp. a surface) is a variety of dimension 1 (resp. 2).
    For a demi-normal variety $X$, we denote by $K_X$ its canonical class.
    \item A pair (resp.\ sub-pair) $(X, \Delta)$ consists of a demi-normal variety $X$ and a boundary (resp.\ sub-boundary) Mumford $\mathbb{Q}$-divisor $\Delta$ with coefficients in $[0,1]$ (resp. in $(-\infty, 1]$) such that $K_X+\Delta$ is $\mathbb{Q}$-Cartier.
    \item Given a pair $(X,D)$, we say that $f \colon Y \to X$ is a log resolution if $f$ is a proper birational morphism such that $Y$ is regular, the exceptional locus $\Ex(f)$ is purely divisorial and $\Ex(f) \cup f_*^{-1}(\Supp(D))$ is snc.
    \item Let $f \colon Y \to X$ be a proper birational morphism of normal varieties. We always choose canonical divisors compatibly, i.e. such that $f_*K_Y=K_X$.
    If $(X, \Delta)$ is a pair, we write
    $$K_Y+f_*^{-1}\Delta=f^*(K_X+\Delta)+ \sum a(E_i, X, \Delta) E_i,$$
    where the $E_i$ run through the exceptional divisors of $f$. The numbers $a(E_i, X, \Delta) \in \mathbb{Q}$ are called the discrepancies of $E_i$.
    We call the $\Q$-divisor $\Delta_Y=f_*^{-1}\Delta-\sum_i a(E_i,X,\Delta)E_i$ the log pull-back of $\Delta$.
    \item We use \cite{Kol13} as a reference for the definitions of the singularities (e.g. klt, dlt, log canonical and semi-log canonical) appearing in the MMP.
    \item A projective pair $(X, \Delta)$ is \emph{log Fano}  if $(X, \Delta)$ has klt singularities and $-(K_X + \Delta)$ is ample. A log Fano pair of dimension 2 is also called a \emph{log del Pezzo pair}.
    A projective pair $(X, \Delta)$ is \emph{log Calabi--Yau} (resp. semi-log canonical Calabi--Yau) if $(X, \Delta)$ has log canonical (resp. semi-log canonical) singularities and $K_X + \Delta \equiv 0$.
    If $K_X+\Delta \sim_{\mathbb{Q}} 0$, we define the global index of $(X, \Delta)$ as $\ind(K_X+\Delta)=\min \left\{m\in\Z_{>0} \mid m(K_X+\Delta) \sim 0 \right\}$.
    For a semi-log canonical Calabi--Yau surface pair in positive characteristic, $K_X+\Delta\sim_{\Q}0$ by abundance \cite{Tan16,Pos23}.
\end{enumerate}

\subsection{Some results on klt surface singularities}

We collect some results on klt surface singularities that we use in the sequel.
Recall that surface singularities of klt type are rational by \cite[Proposition 2.28]{Kol13}.
We start by recalling that we can extract a single divisor of negative discrepancy.

\begin{lemma} \label{lem: special_extraction}
    Let $(X, \Delta)$ be a klt surface singularity.
    Let $E$ be an exceptional divisor over $X$ with discrepancy $-1<a(E, X, \Delta) <0$.
    Then there exists a proper birational morphism $f \colon Y \to X$ whose exceptional locus is the prime divisor $E$.
    In particular,
    $$K_Y+f_*^{-1}\Delta+c E = f^*(K_X+\Delta),$$ where $c=-a(E,X,\Delta)>0$ and $(Y, cE)$ is a klt pair.
\end{lemma}

\begin{proof}
    The proof is the same as that of \cite[Corollary 1.38]{Kol13}, using the MMP for surfaces \cite{Tan18}.
\end{proof}

We say that a pair $(X,\Delta)$ has $\varepsilon$-klt singularities if $a(E, X, \Delta)>-1+\varepsilon$ for every prime divisor $E$ over $X$.
We recall the explicit description of $\frac{1}{2}$-klt non-Gorenstein surface singularities.

\begin{lemma}[{see \cite[Proposition A.16(1)]{Lac24}}]
\label{lem: bounds_discrepancies}
    Let $(x \in X)$ be a non-Gorenstein $\frac{1}{2}$-klt
    surface singularity. Let $f \colon Y \to X$ be its minimal
    resolution, and write
    \[
        K_Y + \sum_{i=1}^r c_i E_i = f^*K_X.
    \]
    Then the following hold.
    \begin{enumerate}
        \item The exceptional divisor of $f$ is a chain of $r$
        smooth rational curves $E_r,\ldots,E_1$, with
        $E_r^2=-3$ and $E_i^2=-2$ for $1\leq i<r$.
        Its weighted dual graph is
        \[
        \begin{tikzpicture}[
            baseline=(current bounding box.center),
            vertex/.style={circle, draw, fill=white, inner sep=2pt}
        ]
            \node[vertex, label=above:{$E_r$},
                  label=below:{$-3$}] (Er) at (0,0) {};
            \node[vertex, label=above:{$E_{r-1}$},
                  label=below:{$-2$}] (Er1) at (1.5,0) {};
            \node (dots) at (3,0) {$\cdots$};
            \node[vertex, label=above:{$E_1$},
                  label=below:{$-2$}] (E1) at (4.5,0) {};
            \draw (Er) -- (Er1) -- (dots);
            \draw (dots) -- (E1);
        \end{tikzpicture}
        \]

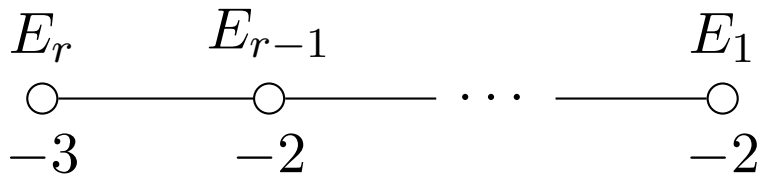
        \item The coefficients $c_i=-a(E_i,X)$ are given by
        \[
            c_i = \frac{i}{2r+1}
            \qquad \text{for } 1\leq i\leq r.
        \]
    \end{enumerate}
\end{lemma}
We recall the notion of a \emph{special point} of a klt surface pair with standard coefficients, introduced in \cite[Theorem 3.10]{KTT+24}.

\begin{definition} \label{def: special_points}
Let $(X,\Delta)$ be a klt surface pair with standard coefficients. We say that a closed point $x\in X$ is a \emph{special point of type $A_{2n}$}, for some $n\geq 1$, if $X$ is smooth at $x$, $\Delta=\frac{1}{2}C$ in a neighbourhood of $x$ and $C$ has an $A_{2n}$-singularity at $x$. By this we mean that the weighted dual graph of the minimal log resolution of $(X,C)$ over $x$, with the strict transform of $C$ marked, is the same as that of the minimal log resolution of $(\mathbb A^2_{x,y},(y^2-x^{2n+1}=0))$ at the origin.
\end{definition}

For the configuration of curves obtained after resolving $C$, we refer to \cite[Theorem 3.10, Figure 1]{KTT+24}.
By \cite[Theorem 3.10]{KTT+24} and Lemma~\ref{lem: bound_type_A2n} below, these are precisely the points $x$ over which no log resolution of $(X,\Delta)$ has effective log pull-back.

\begin{lemma} \label{lem: bound_type_A2n}
    Let $x \in (X, \frac{1}{2}C)$ be a special point of type $A_{2n}$ for some $n\geq 1$.
    Let $f \colon Y \to (X, C)$ be the minimal log resolution over $x$ and define the log pull-back $\Delta_Y(t)$ by
    $K_Y+\Delta_Y(t)=f^*(K_X+tC).$
    Then
    \[ \Delta_Y(t) \geq 0 \text{ if and only if } t \geq \frac{n+1}{2n+1}. \]
\end{lemma}

\begin{proof}
We first blow up the $n$ successive points at which the strict transform of $C$ has multiplicity two. We obtain a morphism $g\colon Z\to X$ such that the strict transform $C_Z$ of $C$ is smooth. Two further blow-ups give the minimal log resolution $f\colon Y\to X$.
Denote by $E_1,\ldots,E_{n+2}$ the strict transforms on
$Y$ of the exceptional curves, indexed in the order
of their creation, and by $C_Y$ the strict transform of $C$.
{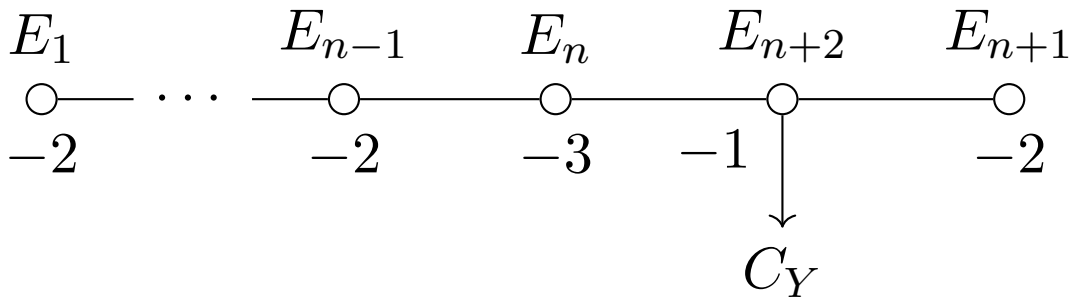
\begin{figure}[ht]
\centering
\begin{tikzpicture}[
    vertex/.style={circle, draw, fill=white, inner sep=2pt}
]
    \node[vertex, label=above:{$E_1$}, label=below:{$-2$}]
        (E1) at (0,0) {};
    \node (dots) at (1,0) {$\cdots$};
    \node[vertex, label=above:{$E_{n-1}$}, label=below:{$-2$}]
        (Em) at (2,0) {};
    \node[vertex, label=above:{$E_n$}, label=below:{$-3$}]
        (En) at (3.4,0) {};
    \node[vertex, label=above:{$E_{n+2}$}, label=below left:{$-1$}]
        (Elast) at (4.9,0) {};
    \node[vertex, label=above:{$E_{n+1}$}, label=below:{$-2$}]
        (Eprev) at (6.4,0) {};

    \draw (E1) -- (dots) -- (Em) -- (En) -- (Elast) -- (Eprev);
    \draw[->] (Elast) -- ++(0,-0.85) node[below] {$C_Y$};
\end{tikzpicture}
\caption{Weighted dual graph of the minimal log resolution of an $A_{2n}$ cusp, as in \cite[Remark~3.11 and Figure~2]{KTT+24}.
The arrow denotes the strict transform $C_Y$. The chain of $n-1$ $(-2)$-curves to the left of $E_n$ is empty for $n=1$.}
\end{figure}}

Denoting the exceptional curves on $Z$ by the same symbols, we have
\[
g^*C=C_Z+\sum_{i=1}^n 2iE_i, \quad K_Z = g^*K_X+\sum_{i=1}^n iE_i.
\]
The curve $C_Z$ is tangent to $E_n$ with intersection multiplicity two. Blowing up the point of tangency and then the resulting triple point, we obtain
\begin{align*}
    &f^*C=C_Y + \sum_{i=1}^n 2i E_i +(2n+1)E_{n+1} + 2(2n+1)E_{n+2}, \\
    &K_Y=f^*K_X+ \sum_{i=1}^n i E_i + (n+1)E_{n+1}+(2n+2)E_{n+2}.
\end{align*}
Consequently,
\[
\begin{aligned}
\Delta_Y(t)
={}&tC_Y+\sum_{i=1}^{n}i(2t-1)E_i
+\bigl((2n+1)t-(n+1)\bigr)E_{n+1}\\
&+2\bigl((2n+1)t-(n+1)\bigr)E_{n+2}.
\end{aligned}
\]
Since
$\frac{n+1}{2n+1}>\frac12$,
all the coefficients of $\Delta_Y(t)$ are nonnegative if and
only if $t\geq (n+1)/(2n+1)$, as required.
\end{proof}

\subsection{Log liftability}

We recall the notions of log liftability and strong log liftability for surface pairs.
\begin{definition}\label{def:strong-lift}
     Let $(X, D)$ be a normal surface pair over $k$, where $D$ is a reduced Weil divisor.
    We say that $(X, D)$ is \emph{log liftable} if $(Y, f_*^{-1}D + E)$ admits a lifting over $W(k)$ in the sense of \cite[Definition 4.1]{BP26} for some log resolution $f \colon Y \to (X, D)$ with exceptional divisor $E$.

    We say that $(X,D)$ is \emph{strongly log liftable} over $W(k)$ if, for some log resolution $f \colon Y \to (X,D)$, there is a commutative diagram
  \begin{equation*}
    \begin{tikzcd}
    (Y, f_*^{-1}D+E) \arrow[r ]\arrow[d, "f"] &
    (\mathcal{Y}, \widetilde{f}_*^{-1}\mathcal{D}+\mathcal{E})\arrow[d, "\widetilde{f}"] \\
    (X, D) \arrow[r] \arrow[d] & (\mathcal{X}, \mathcal{D}) \arrow[d] \\
    \Spec(k) \arrow[r] & \Spec(W(k)),
    \end{tikzcd}
    \end{equation*}
    such that $\widetilde{f}$ is projective and
    \begin{enumerate}
        \item the exceptional locus of $f$ (resp.\ of $\widetilde{f}$) is the divisor $E$ (resp.\ $\mathcal{E}$), and
        \item $(\mathcal{Y}, \widetilde{f}_*^{-1}\mathcal{D}+\mathcal{E})$ (resp.\ $(\mathcal{X}, \mathcal{D})$) is a lifting of $(Y, f_*^{-1}D+E)$ (resp.\ of $(X, D)$).
    \end{enumerate}
    In this case, we say that $(\mathcal{X}, \mathcal{D})$ (resp.\ $\widetilde{f}$) is a \emph{strong log lifting} of $(X,D)$ (resp.\ of $f$).
    We say that a pair $(X,\Delta)$ is log liftable (resp.\ strongly log liftable) if $(X,\Supp(\Delta))$ is so.
    We lift the components of $\Delta$ with their respective coefficients.
\end{definition}

Log liftability has been studied in particular for singular del Pezzo and $K$-trivial surfaces \cite{CTW17,ABL22,BBKW24,KTT+25,KTT+24,BP26}.
We recall a class of strongly log liftable pairs.

\begin{proposition} \label{prop:log_lift_special_dP}
    Let $k$ be an algebraically closed field of characteristic $p>5$.
    Let $(X, \Delta)$ be a klt log del Pezzo pair over $k$, and let $f \colon Y \to (X, \Delta)$ be the minimal log resolution of $(X, \Delta)$, with $K_Y+\Delta_Y = f^*(K_X+\Delta)$.
    If $\Delta_Y \geq 0$, then $(X, \Supp(\Delta))$ is strongly log liftable.
\end{proposition}

\begin{proof}
    Since $X$ is $\Q$-factorial, there exists an effective $f$-anti-ample divisor $G$ on $Y$ with $\Supp(G)=\Ex(f)$.
    For $0<\varepsilon\ll 1$, the pair $(Y,\Delta_Y+\varepsilon G)$ is log del Pezzo.
    By \cite[Theorem 4.10]{KTT+24}, the pair
    \[
        (Y,\Supp(\Delta_Y+\varepsilon G))=(Y,f_*^{-1}\Supp(\Delta)+\Ex(f))
    \]
    lifts to $W(k)$. Since $X$ has rational singularities, we have
    \[
        {h^2(Y,\OO_Y)}=h^2(X,\OO_X)=h^0(X,\OO_X(K_X))=0.
    \]
    Thus $(X,\Supp(\Delta))$ is strongly log liftable by \cite[Proposition 5.2]{BBKW24}.
\end{proof}

\begin{lemma} \label{lem: constant-family}
    Let $(X, \Delta)$ be a projective klt surface pair and let $(\widetilde{X}, \widetilde{\Delta})$ be a projective strong log lifting of $(X,\Delta)$ over $W(k)$.
    Then
    \begin{enumerate}
        \item the Cartier indices of $K_X+\Delta$ and $K_{\widetilde X_K}+\widetilde\Delta_K$ coincide,
        \item if $(X,\Delta)$ is log Calabi--Yau, then {$(\widetilde X,\widetilde\Delta)$ is klt, $K_{\widetilde X/W(k)}+\widetilde\Delta\sim_{\Q}0$} and
        \[
          \ind(K_X+\Delta) \text{ divides }  \ind(K_{\widetilde X_K}+\widetilde\Delta_K).
        \]
    \end{enumerate}
\end{lemma}

\begin{proof}
    Let $f\colon Y\to X$ be a log resolution of $(X,\Supp(\Delta))$ as in Definition~\ref{def:strong-lift}, with reduced exceptional divisor $E=\sum_i E_i$ and projective strong log lifting
    \[
        \widetilde f\colon
        (\widetilde Y,\widetilde f_*^{-1}\Supp(\widetilde\Delta)+\mathcal E)
        \longrightarrow (\widetilde X,\Supp(\widetilde\Delta)).
    \]

    Write
    \[
        K_Y+\Delta_Y=f^*(K_X+\Delta).
    \]
    Since $X$ has rational singularities, a line bundle on $Y$ descends to $X$ if and only if it is numerically trivial over $X$, by \cite[Theorem 12.1(i)]{Lip69} applied locally on $X$.
    Consequently, for any positive integer $m$, the divisor
    $m(K_X+\Delta)$ is Cartier if and only if
    $m(K_Y+\Delta_Y)$ is integral.
    Write $\Delta_Y=f_*^{-1}\Delta+\sum_i b_iE_i$. Since the intersection matrix of the exceptional curves is negative definite, the coefficients $b_i$ are uniquely determined by the equations
\[
  \sum_i b_i(E_i\cdot E_j)
  =-(K_Y+f_*^{-1}\Delta)\cdot E_j
\]
    for every $j$. By \cite[Proposition 6.2(a)]{BBKW24}, the weighted dual graph of the exceptional locus is preserved under the lifting. Since the strict transforms of the components of $\Delta$ lift together with the exceptional curves, their intersection numbers are also preserved. Thus, by adjunction, the system of equations is the same on the generic fibre.
    By \cite[Proposition 6.2(b)]{BBKW24}, the generic fibre has rational singularities and is thus $\Q$-factorial by \cite[Proposition 10.9]{Kol13}. It follows that the log pull-back has the same coefficients on both fibres. Applying \cite[Theorem 12.1(i)]{Lip69} on the generic fibre proves~(i).

    For~(ii), let $\widetilde\Delta_Y$ be the $\Q$-divisor on $\widetilde Y$ obtained by lifting the components of $\Delta_Y$ with the same coefficients.
    Set $M=K_{\widetilde Y/W(k)}+\widetilde\Delta_Y$. By the above computation,
    \[
        M_K=\widetilde f_K^*(K_{\widetilde X_K}+\widetilde\Delta_K).
    \]
    In particular, $(\widetilde X_K,\widetilde\Delta_K)$ is klt. Let $H$ be a relatively ample divisor on $\widetilde Y$. Since $M|_Y\equiv 0$, by constancy of intersection numbers we have $M_K^2=M_K\cdot H_K=0$. Thus $M_K\equiv 0$ by the Hodge index theorem. Hence the generic fibre is log Calabi--Yau.

    By abundance in characteristic zero \cite{Gon13}, the generic fibre has finite global index $m$. We may compute $m$ on the geometric generic fibre by flat base change for global sections. Thus
    $m(K_{\widetilde X_K}+\widetilde\Delta_K)\sim 0$.
    Since $mM_K\sim 0$ and $\widetilde\Delta_Y$ has only horizontal components, $mM$ is integral and linearly equivalent to a divisor supported on the special fibre. As $Y$ is irreducible and $Y=\divisor(p)$, we deduce that $mM\sim 0$.
    Pushing forward by $\widetilde f$, we obtain
    \[
        m(K_{\widetilde X/W(k)}+\widetilde\Delta)\sim 0.
    \]
    Since every $\widetilde f$-exceptional prime divisor is horizontal, the equality on the generic fibre gives $M=\widetilde f^*(K_{\widetilde X/W(k)}+\widetilde\Delta)$. Thus $(\widetilde X,\widetilde\Delta)$ is klt, as $\widetilde f$ is a log resolution and all the coefficients of $\widetilde\Delta_Y$ are less than one.
    Finally, restricting $mM$ to $Y$ and pushing forward by $f$, we obtain $m(K_X+\Delta)\sim 0$.
\end{proof}

\subsection{Cyclic covers}

We need two results on finite covers in arbitrary characteristic.
We first recall the behaviour of klt and log canonical singularities under finite morphisms.

\begin{lemma} \label{lem: discrep_finite_morphism}
    Let $(X,\Delta)$ be a normal pair and let $f\colon Y\to X$ be a finite surjective morphism of degree $r$ coprime to $p$, where $Y$ is normal. Write $K_Y+\Delta_Y=f^*(K_X+\Delta)$ and suppose that $\Delta_Y\geq 0$.
    Then the following hold.
    \begin{enumerate}
        \item If $(Y, \Delta_Y)$ is klt (resp. log canonical), then so is $(X, \Delta)$.
        \item If $f$ is Galois and $(X, \Delta)$ is klt (resp. log canonical), then so is $(Y, \Delta_Y)$.
    \end{enumerate}
\end{lemma}

\begin{proof}
    We follow the computation in \cite[Proposition 5.20]{KM98}, taking into account possible wild ramification.
    Since $p\nmid r$, the morphism $f$ is separable.
    Let $\varphi \colon X' \to X$ be a proper birational morphism of normal varieties, and consider the normalisation of the main component of the base change
    \[
    \begin{tikzcd}
        Y' \arrow[r, "\varphi_Y"] \arrow[d, "f'"']
            & Y \arrow[d, "f"] \\
        X' \arrow[r, "\varphi"']
            & X.
    \end{tikzcd}
    \]
    Let $E\subset X'$ be a prime divisor, and let $F\subset Y'$
    be a prime divisor lying above $E$, with ramification index $e_F$.
    If $f'$ is tamely ramified at $F$, the ramification formula gives, near the generic point of $F$,
    \begin{align*}
        K_{Y'}&=f'^*K_{X'}+(e_F-1)F\\
               &=f'^*\varphi^*(K_X+\Delta)+\bigl(e_Fa(E,X,\Delta)+e_F-1\bigr)F.
    \end{align*}
    Comparing this with
    \[
        K_{Y'}=\varphi_Y^*(K_Y+\Delta_Y)+a(F,Y,\Delta_Y)F,
    \]
    we obtain
    \begin{equation*}
        a(F,Y,\Delta_Y)+1=e_F\bigl(a(E,X,\Delta)+1\bigr). \tag{$*$}
    \end{equation*}

    To prove~(i), consider a divisor $E$ over $X$ and recall that
    \[
        \sum_{F\mid E}e_F[K(F):K(E)]=r.
    \]
    Since $p\nmid r$, at least one summand is prime to $p$.
    For this choice of $F$, the ramification index is prime to $p$
    and the residue field extension is separable, so the
    ramification is tame. Formula~$(*)$ therefore shows that
    $a(E,X,\Delta)>-1$ (resp.\ $\geq -1$) whenever
    $(Y,\Delta_Y)$ is klt (resp.\ log canonical).

    For~(ii), every prime divisor $F$ over $Y$ occurs above a prime divisor $E$
    on a suitable birational model of $X$. The Galois hypothesis and $p\nmid r$ imply that the ramification is tame at every $F$ over $E$.
    Applying~$(*)$ to each of them proves the assertion.
\end{proof}

We apply the cyclic cover construction for $\Q$-divisors in \cite{Amb16} to log Calabi--Yau pairs with standard coefficients.

\begin{lemma} \label{lem: cover-prime-to-p}
    Let $(X, \Delta)$ be a normal pair with standard coefficients and $K_X+\Delta \sim_{\mathbb{Q}} 0$.
    Write $m=\ind(K_X+\Delta)=p^a n$, where $p\nmid n$, and suppose that $n(K_X+\Delta)$ is integral.
    Then there exists a finite cyclic cover $f\colon Y\to X$ of degree $n$ such that
    \begin{enumerate}
    \item the divisor $\Delta_Y=f^* \lfloor \Delta \rfloor$ is reduced and $K_Y+\Delta_Y = f^*(K_X+\Delta)$,
    \item the global index of $K_Y+\Delta_Y$ is $p^a$,
    \item $(X, \Delta)$ is log canonical (resp. klt) if and only if $(Y, \Delta_Y)$ is log canonical (resp. klt).
    \end{enumerate}
\end{lemma}

\begin{proof}
    Write
    \[
        \Delta=B+\Delta', \qquad  \Delta'=\sum_i\left(1-\frac{1}{n_i}\right)D_i,
    \]
    where $B=\lfloor\Delta\rfloor$ is reduced and $n_i\geq 2$.
    Since $n(K_X+\Delta)$ is integral, each $n_i$ divides $n$.
    In particular, $p\nmid n_i$.

    We follow the conventions in \cite{Amb16}.
    Choose $\varphi\in k(X)^\times$ such that
    \[
        \operatorname{div}_X(\varphi)=m(K_X+\Delta).
    \]
    Let $L=k(X)(z)$, where $z^n=\varphi$, and let
    $f\colon Y\to X$ be the normalisation of $X$ in $L$.
    Then $f$ is finite and surjective.
    Since $p\nmid n$ and $\mu_n\subset k$, the extension $L/k(X)$ is cyclic of degree $d$ dividing $n$ and its Galois group acts on $z$ by $d$-th roots of unity. 
    Thus $z^d\in k(X)$ and
    \[
        \divisor_X(z^d)=\frac{d}{n}\divisor_X(\varphi)=p^ad(K_X+\Delta).
    \]
    By the minimality of $m$, we deduce that $n\mid d$, and hence $d=n$.

    We compute the ramification of $f$ in codimension one.
    Since $f$ is Galois of degree prime to $p$, it is tamely ramified over every prime divisor $D$ on $X$. By \cite[Lemma 4.5]{Amb16}, every prime divisor above $D$ has ramification index
    \[
        e_D=\frac{n}{\gcd(n,\operatorname{ord}_D(\varphi))}.
    \]
    If $D$ is not one of the $D_i$, then the coefficient of
    $K_X+\Delta$ at $D$ is integral, so $n\mid \operatorname{ord}_D(\varphi)$ and $e_D=1$.
    If $D=D_i$, write $n=n_i s_i$ and let $k_i\in\mathbb Z$
    be the coefficient of the canonical divisor $K_X$ at $D_i$. Then
    \[
        \ord_{D_i}(\varphi)
        =p^ank_i+p^an\left(1-\frac{1}{n_i}\right)=p^a s_i\bigl(n_i(k_i+1)-1\bigr).
    \]
    Since $\gcd\bigl(n_i,n_i(k_i+1)-1\bigr)=1$ and $p\nmid n$,
    we obtain
    \[
        \gcd(n,\ord_{D_i}(\varphi))=s_i,
        \qquad e_{D_i}=n_i.
    \]

    Thus the Riemann--Hurwitz formula for a tame morphism gives
    \[
        K_Y=f^*\left(K_X+\sum_i \left(1-\frac{1}{e_{D_i}}\right)D_i\right)=f^*(K_X+\Delta').
    \]
    Setting $\Delta_Y=f^*B$, we obtain $K_Y+\Delta_Y=f^*(K_X+\Delta).$

    We now show that $r\coloneqq\ind(K_Y+\Delta_Y)=p^a$.
    Since $\divisor_Y(z)=p^af^*(K_X+\Delta)$, we have $r\mid p^a$.
    Conversely, choose $\psi\in k(Y)^\times$ such that $\divisor_Y(\psi)=r(K_Y+\Delta_Y)$. Taking norms, we obtain
    \[
        \divisor_X(N_{k(Y)/k(X)}\psi)=rn(K_X+\Delta).
    \]
    Thus $p^an\mid rn$, and hence $r=p^a$.

    Finally, (iii) follows from Lemma~\ref{lem: discrep_finite_morphism} since $f$ is Galois.
\end{proof}

\section{Bounds on the Cartier indices of klt Calabi--Yau surfaces}

In this section, we give effective bounds on the indices of klt Calabi--Yau surfaces in characteristic $p>42$. We first treat the case where the boundary is empty.

\begin{proposition} \label{prop:kltCYnoboundary}
    Let $k$ be an algebraically closed field of characteristic $p>37$.
    Let $X$ be a projective klt surface with $K_X \equiv 0$.
    Then $p$ does not divide the index of $X$, that is, $p \nmid \ind(K_X)$.
\end{proposition}

\begin{proof}
    Write $\ind(K_X)=p^a n$, where $p\nmid n$, and suppose by contradiction that $a>0$.
    By passing to the cyclic cover of degree $n$ given by Lemma~\ref{lem: cover-prime-to-p}, we may assume that $\ind(K_X)=p^a$.
    If $X$ has canonical singularities, then $12K_X\sim 0$ by \cite[Theorem 1]{BM77} applied to the minimal resolution of $X$, a contradiction.
    Hence $X$ is not canonical. In this case, $X$ is rational by \cite[Lemma 2.15]{BS23}.
    We distinguish two cases.

    \textbf{Suppose that $X$ is $\frac{1}{2}$-klt.}
    Denote by $\NC(X)$ the set of non-canonical points of $X$, or equivalently, its non-Gorenstein locus.
    Let $Y\to X$ be the minimal resolution. For each $x\in\NC(X)$, let $r_x$ be the number of exceptional curves over $x$.
    By Lemma~\ref{lem: bounds_discrepancies}, $c_{1,x}=1/(2r_x+1)$. Since $p^aK_X$ is Cartier, we deduce that $2r_x+1$ divides $p^a$. In particular, $p\leq 2r_x+1$.
    Applying Lemma~\ref{lem: bounds_discrepancies} again and using $K_X\equiv 0$, we obtain
    \[
        -K_Y^2=K_Y\cdot\left(\sum_{x\in\NC(X)}\sum_{i=1}^{r_x} c_{i,x}E_{i,x}\right)
        =\sum_{x\in\NC(X)}\frac{r_x}{2r_x+1}<\frac{\rho(Y/X)}{2}.
    \]
    Since $Y$ is a smooth rational surface, we also have $K_Y^2+\rho(Y)=10$.
    Thus
    $$\frac{\rho(Y/X)}{2} > -K_Y^2 = \rho(Y)-10 \geq \rho(Y/X)-9,$$
    which implies that $\rho(Y/X)<18.$
    In particular, for every $x\in\NC(X)$ we have $p\leq 2r_x+1\leq 37$, a contradiction.

    \textbf{Suppose that $X$ is not $\frac{1}{2}$-klt.}
    There exist a closed point $x_0\in X$ and an exceptional divisor $E$ over $x_0$ computing the minimal discrepancy at $x_0$ such that $a(E,X)\leq-\frac12$.
    Set $c=-a(E,X)$: since $p^aK_X$ is Cartier, we have $p^ac\in\Z$ and, as $p$ is odd and $X$ is klt, we deduce that $\frac12<c<1$.
    By Lemma~\ref{lem: special_extraction}, there exists a proper birational morphism $\pi\colon Y\to X$ extracting only $E$ such that $K_Y+cE=\pi^*K_X$.
    We run a $K_Y$-MMP
    \[
       \psi\colon Y=Y_0\to Y_1\to\cdots\to Y_\ell=Z.
    \]
    Since $K_Y\equiv-cE$, we end with a rational klt surface $Z$ admitting a Mori fibre space structure $Z\to B$.
    Set $E_Z=\psi_*E$. By \cite[Lemma 2.14]{BS23}, the pair $(Z,cE_Z)$ is klt Calabi--Yau and $K_Y+cE=\psi^*(K_Z+cE_Z)$.
    As $K_Z\not\equiv 0$, we have $E_Z\neq 0$. We distinguish three cases.

    \begin{enumerate}
        \item Suppose that $B \cong \mathbb{P}^1$.
        Let $F$ be a general fibre. Since $F^2=0$, $h^0(F,\OO_F)=1$ and $K_Z\cdot F<0$, adjunction gives $-K_Z\cdot F=2$. Thus $cE_Z\cdot F=2$.
        Since $\frac12<c<1$, we have $E_Z\cdot F=3$ and hence $c=\frac23$, contradicting $p^ac\in\Z$.

        \item Suppose that $B\cong\Spec(k)$ and $(Z,E_Z)$ is log liftable.
        By \cite[Lemma 2.13]{BBKW24} applied to $\psi$, the pair $(Y,E)$ is log liftable. Let $u\colon W\to Y$ be a log resolution of $(Y,E)$ such that $(W,u_*^{-1}E+\Ex(u))$ lifts to $W(k)$. Since $\pi$ extracts only $E$, the composition $\pi\circ u$ is a log resolution of $X$ with reduced exceptional divisor $u_*^{-1}E+\Ex(u)$. As $W$ is rational and $X$ has rational singularities, we obtain a projective strong log lifting of $X$ by \cite[Proposition 5.2]{BBKW24}.
        By Lemma~\ref{lem: constant-family} and \cite[Theorem C]{Bla95} applied to the geometric generic fibre, we have $\ind(K_X)\leq 21$, a contradiction.

        \item Suppose that $B\cong\Spec(k)$ and $(Z,E_Z)$ is not log liftable.
        Since $c>\frac12$ and $\rho(Z)=1$, the pair $(Z,\frac12 E_Z)$ is log del Pezzo. By Proposition~\ref{prop:log_lift_special_dP}, the log pull-back of $\frac12 E_Z$ on the minimal log resolution of $(Z,E_Z)$ is not effective.
        Thus the set $\mathcal S$ of special points of $(Z,\frac12 E_Z)$ is non-empty by \cite[Theorem 3.10]{KTT+24}.
        Let $Z'\to Z$ be the minimal resolution of $Z$, which is an isomorphism over $\mathcal S$, and denote by $E_{Z'}$ the strict transform of $E_Z$.
        By \cite[Theorem 4.9]{KTT+24} applied to $(Z,\frac12 E_Z)$, we have $p_a(E_{Z'})\leq 18$.
        For $x\in\mathcal S$, let $A_{2n_x}$ be the type of the cusp at $x$.
        Over each $x\in\mathcal S$, we perform the first $n_x$ blow-ups of Lemma~\ref{lem: bound_type_A2n}. Since the strict transform has multiplicity two at each centre, each blow-up lowers its arithmetic genus by one. Since the strict transform is integral, we deduce that
        \begin{equation} \label{eq:bound_sings}
            \sum_{x \in \mathcal{S}} n_x \leq p_a(E_{Z'}) \leq 18.
        \end{equation}
	
	We claim that $$c=\max_{x\in\mathcal S}\frac{n_x+1}{2n_x+1}.$$
	For ease of notation, let us set $\lambda=\max_{x\in\mathcal S}\frac{n_x+1}{2n_x+1}$.
	
        \begin{proof}[Proof of the claim]
        Suppose by contradiction that $c>\lambda$. As $\rho(Z)=1$ and $-K_Z$ is ample, $(Z,\lambda E_Z)$ is a klt log del Pezzo pair.
        We show that the log pull-back of $\lambda E_Z$ on the minimal log resolution of $(Z,E_Z)$ is effective. Over $\mathcal S$, this follows from Lemma~\ref{lem: bound_type_A2n}.
        Away from $\mathcal S$, the log pull-back of $\frac12 E_Z$ is effective on some log resolution by \cite[Theorem 3.10]{KTT+24}. Pushing forward to the minimal log resolution and using $\lambda>\frac12$, we deduce the effectivity of the minimal log resolution of $(Z,E_Z)$.        
        By Proposition~\ref{prop:log_lift_special_dP}, the pair $(Z,E_Z)$ is strongly log liftable, a contradiction.

        We now show that $c\geq\lambda$. Let $g\colon V\to X$ be the minimal resolution and write
        \[
            K_V+\Delta_V=g^*K_X,
        \]
        where $\Delta_V$ is effective with snc support, as $X$ is klt.
        We claim that $E$ occurse on $V$. Blowing up a point introduces a coefficient $b_1+b_2-1$ in the log pull-back, where $b_1,b_2$ are the coefficients of the branches through the centre and we set the coefficient of a missing branch equal to zero. Since $b_1,b_2<1$, the new coefficient is strictly smaller than both. Thus $E$ occurs on $V$, as it computes the minimal discrepancy at $x_0$.
        Since $\pi$ extracts only $E$, every curve contracted over $V$ on a common resolution of $V$ and $Y$ is also contracted over $Y$. By rigidity, $g$ factors through a morphism $h\colon V\to Y$. Setting $\varphi=\psi\circ h$, we obtain the following commutative diagram.
        
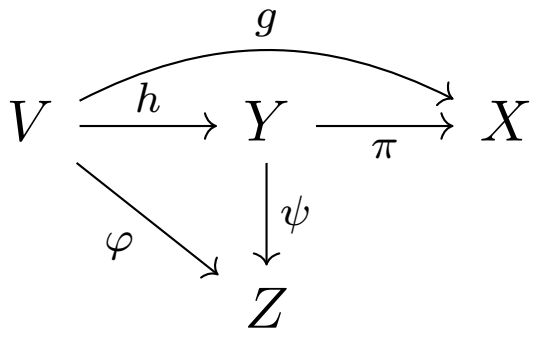
\[
        \begin{tikzcd}
            V \ar[r,"h"] \ar[rr,bend left=27,"g"] \ar[dr,"\varphi"'] & Y \ar[d,"\psi"] \ar[r,"\pi"'] & X\\
            & Z &
        \end{tikzcd}
        \]
        By the crepancy of $\psi$, we have
        \[
            K_V+\Delta_V=h^*(K_Y+cE)=\varphi^*(K_Z+cE_Z).
        \]
        Fix $x\in\mathcal S$. 
        Over a smooth neighbourhood of $x$, the morphism $\varphi$ is a composition of point blow-ups. The strict transform of $E_Z$ on $V$ is the $g$-exceptional curve corresponding to $E$, and is thus smooth. Hence $\varphi$ factors locally through the first $n_x$ blow-ups of Lemma~\ref{lem: bound_type_A2n}. Denote their exceptional curves by $F_1,\ldots,F_{n_x}$. At this stage the strict transform of $E_Z$ is tangent to $F_{n_x}$. As $F_{n_x}$ has coefficient $n_x(2c-1)>0$ in the log pull-back and $\Supp(\Delta_V)$ is snc, $\varphi$ must also extract the divisor $F_{n_x+1}$ obtained by blowing up the point of tangency.
        Thus, by Lemma~\ref{lem: bound_type_A2n},
        \[
           0\leq\operatorname{coeff}_{F_{n_x+1}}\Delta_V=(2n_x+1)c-(n_x+1),
        \]
        as required.
        \end{proof}
        Choose $x\in\mathcal S$ at which the maximum is attained. Since $\gcd(n_x+1,2n_x+1)=1$ and $p^ac\in\Z$, we have $2n_x+1\mid p^a$. Thus $p\leq 2n_x+1\leq 37$ by~\eqref{eq:bound_sings}, a contradiction.
    \end{enumerate}
\end{proof}

We now treat the case of standard coefficients by combining the explicit global ACC in \cite{KTT+24} with the cyclic cover construction.

\begin{theorem} \label{thm: klt-index-bound}
    Let $k$ be an algebraically closed field of characteristic $p>42$.
    Let $(X, \Delta)$ be a projective klt log Calabi--Yau surface pair with standard coefficients.
    Then $p$ does not divide the index $\ind(K_X+\Delta)$.
\end{theorem}

\begin{proof}
    By \cite[Theorem 5.4]{KTT+24}, every coefficient $1-\frac{1}{n_i}$ of $\Delta$ satisfies $n_i\leq 42$.
    Write $\ind(K_X+\Delta)=p^a r$, where $p\nmid r$. Since $n_i\mid p^a r$ and $p>42$, we have $n_i\mid r$ for every $i$.

    As $\lfloor\Delta\rfloor=0$, Lemma~\ref{lem: cover-prime-to-p} gives a cyclic cover $f\colon Y\to X$ of degree $r$ such that $K_Y=f^*(K_X+\Delta)$ and $\ind(K_Y)=p^a$.
    Since $Y$ is klt by Lemma~\ref{lem: discrep_finite_morphism} and $K_Y\equiv 0$, we deduce that $a=0$ by Proposition~\ref{prop:kltCYnoboundary}.
\end{proof}

Arguing as in \cite[Lemma 2.3]{Zha91}, we obtain the following bound on the global index.

\begin{corollary} \label{cor: bound_index}
    Let $k$ be an algebraically closed field of characteristic $p>42$.
     Let $(X,\Delta)$ be a projective klt log Calabi--Yau surface pair with standard coefficients. Then $\ind(K_X+\Delta) \leq 66$.
\end{corollary}

\begin{proof}
    Set $r=\ind(K_X+\Delta)$. By Theorem~\ref{thm: klt-index-bound} and Lemma~\ref{lem: cover-prime-to-p}, there exists a cyclic cover $f\colon Y\to X$ of degree $r$ such that $Y$ is klt and $K_Y\sim 0$. In particular, $Y$ has canonical singularities.
    Let $Y'\to Y$ be the minimal resolution. Since $K_{Y'}\sim 0$ and $p>3$, the surface $Y'$ is either an abelian surface or a K3 surface.
    Let $\sigma$ be a generator of the group of deck transformations. By uniqueness of the minimal resolution, $\sigma$ lifts to an automorphism of $Y'$ of order $r$.
    If $Y'$ is a K3 surface, we have $r\leq 66$ by \cite{Keu16}.

    Suppose that $Y'$ is an abelian surface. Since an abelian variety contains no rational curves, we have $Y'=Y$.
    By the construction of the canonical cover, $\sigma^*\omega=\zeta_r\omega$ for a generator $\omega$ of $H^0(Y,\omega_Y)$ and a primitive $r$-th root of unity $\zeta_r$.
   
    Set $\tau=t_{-\sigma(0)}\circ\sigma$. Since $\tau(0)=0$, it is a group automorphism of $Y$.
    By induction on $j$, we have $\sigma^j(y)=\tau^j(y)+\sigma^j(0)$ for every $j\geq 1$. Taking $j=r$, we obtain $\tau^r=1$. As translations preserve $\omega$, we have $\tau^*\omega=\zeta_r\omega$. Thus $\tau$ has order $r$.
    By the bound for finite-order group automorphisms of abelian surfaces in \cite[Lemma 2.10]{BWX26a}, we conclude that $r\leq 12$.
\end{proof}

\begin{remark}
    In characteristic zero, Blache proved that $\ind(K_X)\leq 21$ when $\Delta=0$ \cite{Bla95}.
    For klt Calabi--Yau surface pairs with standard coefficients, the bound in Corollary~\ref{cor: bound_index} is sharp, as the example in \cite[Theorem 3.3]{ETW26} also works in characteristic $p>42$.
    We leave open whether the bound on the characteristic in Corollary~\ref{cor: bound_index} can be improved.
\end{remark}

We now consider the Cartier indices of arbitrary Weil divisors on klt Calabi--Yau surfaces. We first treat the case of $K$-trivial surfaces with canonical singularities.

\begin{lemma}\label{lem:canonical-weil-index}
Let $k$ be an algebraically closed field of characteristic $p>3$,
and let $Y$ be a projective canonical surface with $K_Y\sim 0$.
Then $\Lambda(22)D$ is Cartier for every integral Weil divisor
$D$ on $Y$, where
$\Lambda(m)=\operatorname{lcm}(1,\dots,m)$.
\end{lemma}

\begin{proof}
Let $\pi \colon S\to Y$ be the minimal resolution.
Since $\pi$ is crepant, we have $K_S\sim 0$.
By \cite{BM77}, the surface $S$ is either an abelian
surface or a smooth K3 surface.
In the former case, $S$ contains no rational curves, so $\pi$
is an isomorphism and the assertion follows.

Suppose that $S$ is a K3 surface.
Let $R$ be the lattice generated by the exceptional curves of $\pi$, equipped with the intersection pairing. Then $\operatorname{rk}R=\rho(S/Y)\leq \rho(S)-1\leq 21$ and $R$ is an orthogonal direct sum of negative definite root lattices of ADE type.
The exponents of the discriminant groups of these root lattices are given by the following table.
\[
\begin{array}{c|cccccc}
\text{type}
    & A_r & D_r\ (r\text{ even}) & D_r\ (r\text{ odd})
    & E_6 & E_7 & E_8 \\ \hline
\text{exponent}
    & r+1 & 2 & 4 & 3 & 2 & 1.
\end{array}
\]
Since each summand has rank at most $21$, $\Lambda(22)$ annihilates the discriminant group of each summand and hence also $R^\vee/R$.
Let $D_S$ be the strict transform of $D$, and write $
    \pi^*D=D_S+Z=D_S+\sum_i\alpha_iE_i$ for $\alpha_i\in \mathbb Q$.
For every exceptional curve $E_j$, we have $
    Z\cdot E_j=-D_S\cdot E_j\in\mathbb Z$,
so $Z\in R^\vee$.
Since $\Lambda(22)$ annihilates $R^\vee/R$, it follows that
$\Lambda(22)Z\in R$.
Hence $\Lambda(22)\pi^*D$ is an integral divisor on the smooth
surface $S$, and is therefore Cartier.
Since $Y$ has rational singularities and $\pi^*D$ is numerically trivial over $Y$, we conclude that $\Lambda(22)D$ is Cartier by \cite[Theorem 12.1(i)]{Lip69}.
\end{proof}

\begin{corollary}\label{cor:weil-bound}
    Let $k$ be an algebraically closed field of characteristic $p>42$.
    Let $(X,\Delta)$ be a projective klt log Calabi--Yau surface pair with standard coefficients. Then $\Lambda(22)\ind(K_X+\Delta)D$ is Cartier for every Weil divisor $D$ on $X$. In particular, $p$ does not divide the Cartier index of $D$.
\end{corollary}

\begin{proof}
    Set $r=\ind(K_X+\Delta)$. By Theorem~\ref{thm: klt-index-bound}, the canonical cover $f\colon Y\to X$ has degree $r$ coprime to $p$. By Lemma~\ref{lem: cover-prime-to-p}, $Y$ is a $K$-trivial surface with canonical singularities.
    Thus $\Lambda(22)f^*D$ is Cartier by Lemma~\ref{lem:canonical-weil-index}.
    Fix $x\in X$. Since the inverse image of $\Spec\OO_{X,x}$ is semi-local, we can write $\Lambda(22)f^*D=\divisor_Y(u)$ over a neighbourhood of $x$. Taking norms, we obtain
    \[
        r\Lambda(22)D=\divisor_X(N_{k(Y)/k(X)}u)
    \]
    on this neighbourhood, as required.
\end{proof}

\section{Bounds on the global index of slc Calabi--Yau surfaces}

In this section, we prove that the global index of a semi-log canonical Calabi--Yau surface pair with standard coefficients is coprime to the characteristic $p$ whenever $p>42$.
We start with the normal case.

\begin{proposition} \label{prop: bound_log_canonical}
    Let $k$ be an algebraically closed field of characteristic $p>42$.
    If $(X, \Delta)$ is a log canonical Calabi--Yau surface pair over $k$ with standard coefficients, then $p$ does not divide the global index of $K_X+\Delta$.
\end{proposition}

\begin{proof}
    Write
    \[
        \Delta=D+\sum_i\left(1-\frac{1}{n_i}\right)D_i,\qquad D=\lfloor\Delta\rfloor.
    \]
    By the global ACC for surfaces \cite[Theorem 5.4]{KTT+24}, we have $n_i\leq 42$.
    Write $\ind(K_X+\Delta)=p^a r$, where $p\nmid r$, and suppose by contradiction that $a>0$.
    Since $n_i\mid p^a r$ and $p>42$, we have $n_i\mid r$ for every $i$.

    By Lemma~\ref{lem: cover-prime-to-p}, there exists a cyclic cover $q\colon Y\to X$ of degree $r$ such that $K_Y+B=q^*(K_X+\Delta)$, where $(Y,B)$ is log canonical, $B$ is reduced and $\ind(K_Y+B)=p^a$.
    By Theorem~\ref{thm: klt-index-bound}, the pair $(Y,B)$ is not klt.

    Let $f\colon (Z,B_Z+E)\to(Y,B)$ be a dlt modification \cite[Theorem 4.7]{Tan18}, where $B_Z$ is the strict transform of $B$ and $E$ is the reduced exceptional divisor of $f$. Since $(Y,B)$ is not klt, we have $B_Z+E\neq 0$. Moreover, $p^a(K_Z+B_Z+E)\sim 0$.

    We claim that $Z$ is smooth along $B_Z+E$. Since the pair is dlt, the irreducible components of $B_Z+E$ are smooth and any two of them meet in the snc locus of the pair.
    Let $C$ be an irreducible component of $B_Z+E$. By adjunction \cite[Theorem 3.36]{Kol13}, we have
    \[
       (K_Z+C)\cdot C=2g(C)-2+\sum_{x\in\Sing(Z)\cap C}\left(1-\frac{1}{n_x}\right),
    \]
    where $n_x>1$. Near such a point $x$, we have $B_Z+E=C$. Since $p^a(K_Z+C)$ is Cartier at $x$, the coefficient of the different at $x$ belongs to $\frac{1}{p^a}\Z$. Thus $n_x\mid p^a$.
    We obtain
    \[
       0=(K_Z+B_Z+E)\cdot C
        =2g(C)-2+(B_Z+E-C)\cdot C+
         \sum_{x\in\Sing(Z)\cap C}\left(1-\frac{1}{n_x}\right).
    \]
    Since $(B_Z+E-C)\cdot C$ is a non-negative integer, the sum $(B_Z+E-C)\cdot C+\sum_{x\in\Sing(Z)\cap C}\left(1-\frac{1}{n_x}\right)$ is an integer at most $2$. 
    As $p>3$, each summand thus belongs to $[\frac45,1]$ and thus the only possibility is that the sum is empty. This proves the claim.

    Let $g\colon V\to Z$ be the minimal resolution, which is an isomorphism over a neighbourhood of $B_Z+E$. Write
    \[
        K_V+B_V+E_V+\Gamma=g^*(K_Z+B_Z+E)\sim_{\Q}0,
    \]
    where $B_V$ and $E_V$ are the strict transforms of $B_Z$ and $E$, respectively. Then $\Gamma\geq 0$ and $\Gamma\cdot(B_V+E_V)=0$.

    Suppose that $V$ is rational. Since $B_V+E_V\neq 0$, Serre duality gives
    \[
        h^2(V,\OO_V(K_V+B_V+E_V))=h^0(V,\OO_V(-B_V-E_V))=0.
    \]
    By Riemann--Roch, we obtain
    \begin{align*}
        h^0(V,\OO_V(K_V+B_V+E_V))
        &\geq 1+\tfrac12(K_V+B_V+E_V)\cdot(B_V+E_V)\\
        &=1-\tfrac12\Gamma\cdot(B_V+E_V)=1.
    \end{align*}
    Hence $K_V+B_V+E_V\sim D'\geq 0$ and $D'+\Gamma\sim_{\Q}0$. Thus $D'=\Gamma=0$. Pushing forward to $Y$, we obtain $K_Y+B\sim 0$, a contradiction.

    Suppose that $V$ is not rational. We argue as in the proof of \cite[Proposition 5.8]{BP26}.
    Running a $K_V$-MMP, we obtain a birational morphism $h\colon V\to T$ and a $\mathbb P^1$-bundle $\pi\colon T\to A$ over a curve of genus at least one.
    As $K_V+B_V+E_V+\Gamma\sim_{\Q}0$, we have
    \[
        K_V+B_V+E_V+\Gamma=h^*(K_T+B_T+E_T+\Gamma_T),
    \]
    where the subscript $T$ denotes the push-forward by $h$.

    As $Z$ is klt, every component of $\Gamma$ is rational. Thus $\Gamma_T$ is vertical over $A$. For a general fibre $F$ of $\pi$, we have
    \[
       (B_T+E_T)\cdot F=-K_T\cdot F=2.
    \]
    Let $C$ be a horizontal component of $B_T+E_T$. The normalisation of $C$ dominates $A$, and hence $p_a(C)\geq 1$. By adjunction,
    \[
        0=2p_a(C)-2+(B_T+E_T-C+\Gamma_T)\cdot C.
    \]
    Thus $C$ is a smooth curve of genus one, disjoint from the remaining components of the boundary. Since every fibre is irreducible and meets $C$, we deduce that $\Gamma_T=0$ and that $B_T+E_T$ has no vertical components.
    It follows that $B_T+E_T$ is either the disjoint union of two sections or a single double section.

    By \cite[Theorem 4.4]{Tan18}, there exists a divisor $L$ of degree zero on $A$ such that $K_T+B_T+E_T\sim\pi^*L$. By adjunction,
    \[
        0\sim K_C\sim(K_T+B_T+E_T)|_C\sim(\pi|_C)^*L.
    \]
    Taking norms, we obtain $\deg(\pi|_C)L\sim 0$. Since $\deg(\pi|_C)$ is either $1$ or $2$, we have $2L\sim 0$. Pulling back by $\pi\circ h$ and pushing forward to $Y$, we obtain $2(K_Y+B)\sim 0$, which contradicts $\ind(K_Y+B)=p^a$.
\end{proof}

To treat the semi-log canonical case, we need the following descent criterion.

\begin{lemma} \label{lem: descent_triviality_p_power}
Let $T$ be a proper, connected, reduced, weakly normal $S_2$ surface over an algebraically closed field $k$ of characteristic $p>0$.
Let $\nu\colon T^\nu\to T$ be the normalisation and let $j\colon U\hookrightarrow T$ be an open immersion with finite complement.
Let $\mathcal F$ be a coherent $S_2$ sheaf of rank one on $T$, locally free on $U$, such that $(\nu^*\mathcal F)^{**}$ is trivial on every irreducible component of $T^\nu$.
If $\mathcal F^{[p^h]}\simeq\OO_T$ for some integer $h\geq 0$, then $\mathcal F\simeq\OO_T$.
\end{lemma}

\begin{proof}
Fix an isomorphism
$\varphi:\mathcal F^{[p^h]}\xrightarrow{\sim}\OO_T$.
Write $T^\nu=\coprod_i T_i$, and set
$\mathcal L=(\nu^*\mathcal F)^{**}$.
By assumption, $\mathcal L|_{T_i}\simeq\OO_{T_i}$ for every $i$.

Over $\nu^{-1}(U)$, the pull-back of $\varphi$ induces an
isomorphism $\mathcal L^{\otimes p^h}|_{\nu^{-1}(U)} \simeq\OO_{\nu^{-1}(U)}$.
Since $T^\nu$ is normal and
$T^\nu\setminus\nu^{-1}(U)$ is finite, this isomorphism
extends uniquely to all of $T^\nu$.
Choose a generating global section $s_i$ of $\mathcal L|_{T_i}$.
Under this isomorphism, $s_i^{\otimes p^h}$ maps to a nonzero
constant $c_i\in k^\times$, since $T_i$ is proper and integral
over the algebraically closed field $k$.
Replacing $s_i$ by $c_i^{-1/p^{h}}s_i$, we may assume that
$s_i^{\otimes p^h}$ maps to $1$.
The sections $s_i$ define a generating section $s$ of $\mathcal L$.

We show that $s|_{\nu^{-1}(U)}$ descends to $U$.
Let $V\subseteq U$ be an affine open subset on which
$\mathcal F$ is free with generator $v$. Write
\[
s=b\,\nu^*v,\qquad
b\in\Gamma(\nu^{-1}(V),\OO_{T^\nu})^\times.
\]
Writing $a=\varphi(v^{\otimes p^h})\in\Gamma(V,\OO_V)^\times$,
we obtain $b^{p^h}=\nu^*(a^{-1})$.
By weak normality and \cite{Yan83} (see also \cite[Proposition 2.9]{AP26}), we have $b\in\Gamma(V,\OO_V)$. Since $b^{p^h}=a^{-1}$ is a unit, so is $b$. Thus $bv$ generates $\mathcal F|_V$ and pulls back to $s$.

The local sections agree on overlaps since $T$ is reduced and their pull-backs to the normalisation agree. Thus they trivialise $\mathcal F|_U$.
Finally, since $\mathcal F$ and $\OO_T$ are $S_2$ and
$T\setminus U$ has codimension at least two, we conclude that
\[
    \mathcal F\simeq j_*(\mathcal F|_U)\simeq j_*\OO_U\simeq\OO_T.\qedhere
\]
\end{proof}

\begin{theorem}
    Let $k$ be an algebraically closed field of characteristic $p>42$.
    Let $(X, \Delta)$ be a semi-log canonical Calabi--Yau surface pair over $k$ with standard coefficients. Then $p$ does not divide the global index of $K_X+\Delta$.
\end{theorem}

\begin{proof}
    Let $\nu \colon X^\nu = \coprod_i X_i^\nu \to X$ be the normalisation and write
\[
K_{X_i^\nu}+\Delta_i
= \nu^*(K_X+\Delta)|_{X_i^\nu},
\]
where $\Delta_i$ is the sum of the strict transform of $\Delta$ on $X_i^\nu$ and the conductor divisor $D_i$.
Write $\operatorname{ind}(K_X+\Delta)=p^a r$, where $p \nmid r$.
Since each $(X_i^\nu,\Delta_i)$ is a log canonical Calabi--Yau surface pair with standard coefficients, its global index is coprime to $p$ by Proposition~\ref{prop: bound_log_canonical}.
As it divides $p^a r$, we deduce that $r(K_{X_i^\nu}+\Delta_i)\sim 0$ for every $i$. In particular, $r\Delta$ is integral.

Consider the rank-one reflexive sheaf
\[
\mathcal{F} \coloneqq \mathcal{O}_X(r(K_X+\Delta)).
\]
Since $X$ is Gorenstein in codimension one and no component of $\Delta$ is contained in the double locus of $X$, the sheaf $\mathcal{F}$ is locally free in codimension one.
Moreover,
\[
\mathcal{F}^{[p^a]} \simeq \mathcal{O}_X
 \text{ and }
(\nu^*\mathcal{F})^{**}|_{X_i^\nu}
\simeq \mathcal{O}_{X_i^\nu}\bigl(r(K_{X_i^\nu}+\Delta_i)\bigr)
\simeq \mathcal{O}_{X_i^\nu},
\]
where the first isomorphism in the second assertion can be checked in codimension one.

Since $X$ is $S_2$ and nodal in codimension one, it is weakly normal by \cite[Corollary 2.9]{Pos25}, as $p\neq 2$.
We can thus apply Lemma~\ref{lem: descent_triviality_p_power} to deduce that $\mathcal{F} \simeq \mathcal{O}_X$.
Hence $a=0$, as required.
\end{proof}

By taking the canonical cover associated to $K_X+\Delta$, we deduce the following uniformisation statement for log Calabi--Yau surface pairs.

\begin{corollary}
    Let $k$ be an algebraically closed field of characteristic $p>42$.
    Let $(X,\Delta)$ be a semi-log canonical Calabi--Yau surface pair over $k$ with standard coefficients. Then there exist a finite cover $f\colon Y\to X$ of degree $r$ coprime to $p$ and an integral divisor $D$ on $Y$ such that $(Y,D)$ is semi-log canonical and
    \[
        K_Y+D\sim f^*(K_X+\Delta)\sim 0.
    \]
\end{corollary}

Gorenstein Calabi--Yau pairs have been classified in the normal case in \cite{BPRZ26,BP26}. For a partial classification in the non-normal case, we refer to \cite{BWX26a}.

\begin{remark}
As stated in Theorem~\ref{thm: main} and Corollary~\ref{cor:klt_case}, our results on the index of projective log Calabi--Yau surfaces hold over any perfect field $k$.
To see this, it suffices to make the following two observations.
First, since the extension $k\subset\overline{k}$ is separable, the pair $(X_{\overline{k}},\Delta_{\overline{k}})$ is klt (resp.\ log canonical, semi-log canonical) whenever $(X,\Delta)$ is.
Second, for every positive integer $m$ such that $m\Delta$ is integral, we have
\[
    \mathcal{O}_X\bigl(m(K_X+\Delta)\bigr)\otimes_k\overline{k}
    \simeq \mathcal{O}_{X_{\overline{k}}}
    \bigl(m(K_{X_{\overline{k}}}+\Delta_{\overline{k}})\bigr).
\]
Thus, if $m(K_{X_{\overline{k}}}+\Delta_{\overline{k}})\sim 0$, flat base change shows that both $m(K_X+\Delta)$ and $-m(K_X+\Delta)$ are linearly equivalent to effective divisors.
Since $X$ is projective, we deduce that $m(K_X+\Delta)\sim 0$.
\end{remark}

\let\amsbibitem\bibitem
\def\companionkey{BWX26a}
\def\bibitem[#1]#2{%
  \def\currentkey{#2}%
  \ifx\currentkey\companionkey
    \amsbibitem[#2]{#2}%
  \else
    \amsbibitem[#1]{#2}%
  \fi}
\bibliographystyle{amsalpha}
\bibliography{ATPC}
\end{document}